\documentclass[11pt,a4paper]{article}
\usepackage[T1]{fontenc}
\usepackage{lmodern}
\usepackage[margin=24mm]{geometry}
\usepackage{graphicx}
\usepackage{amsmath,amsthm,amssymb}
\usepackage{microtype}
\usepackage{xcolor}
\usepackage{tikz}
\usepackage{hyperref}
\definecolor{ink}{HTML}{23465C}
\definecolor{accent}{HTML}{A65423}
\definecolor{bluewash}{HTML}{EAF1F5}
\definecolor{orangewash}{HTML}{FAEEDF}
\hypersetup{colorlinks=true,linkcolor=ink,citecolor=ink,urlcolor=ink,
 pdftitle={Completeness and Discriminability of Tensor-Contraction Moment Invariants}}
\newtheorem{theorem}{Theorem}
\newtheorem{corollary}[theorem]{Corollary}

\allowdisplaybreaks[1]
\title{Completeness and Discriminability of\\Tensor-Contraction Moment Invariants}
\author{\small Roxana Bujack$^{1}$, Tomas Karella$^{1}$, M. Cerezo$^{1}$\\
\small Derek DeSantis$^{1}$, Emily Shinkle$^{1}$\\
\small Alice Allen$^{2}$, Nicholas Lubbers$^{1}$\\[0.7em]
\small $^{1}$Los Alamos National Laboratory, Los Alamos, NM 87545, USA\\
\small $^{2}$Max Planck Institute for Polymer Research, 55128 Mainz, Germany}
\date{}

\begin{document}
\maketitle
\begin{abstract}
Tensor contractions have long been used to construct moment invariants for
pattern recognition. Their completeness was stated as a conjecture.
We resolve this conjecture for three-dimensional scalar moments through an
explicit proof using classical invariant theory. Every rotation- and
reflection-invariant polynomial is a finite linear combination of complete
contractions. This establishes algebra generation. From that follow algebraic completeness directly and discriminability from an orbit-separation theorem.
\end{abstract}

\section{Introduction}\label{sec:introduction}
Moment invariants describe a pattern using functions that do not change when an input pattern is rotated. Since Hu's work on planar images~\cite{Hu62} and Lo and
Don's three-dimensional construction~\cite{LD89}, they have become an
established tool for pattern recognition. The tensor method provides a
systematic way to construct them: form tensor products of moments and
contract all indices. This approach has been used for scalar, vector, and
tensor fields~\cite{langbein2009generalization,Suk2011tensor,bujack2017tensor}
and continues to be developed for invariant generation and descriptor
selection~\cite{suk2026framework,allen2026optimal}. Typically, a set of tensor invariants is constructed for characterizing patterns of interest. 

Useful pattern description sets need more qualities than invariance. Wood
\cite{wood1996invariant} discussed \textbf{discriminability} and \textbf{minimality} for a given set: different patterns should remain distinguishable unless they are related by
an allowed transformation, and the descriptor should contain no unnecessary
entries. Going further, Flusser~\cite{Flu00} made \textbf{independence} and \textbf{completeness}
central to the construction of moment-invariant bases. These requirements
raise two questions: does the construction retain all invariant information,
and which of its candidates are needed to retain it?

Practically speaking, the tensor approach has been effective even though these guarantees are often not made explicit; instead, more tractable constructions have been explored. Suk and Flusser~\cite[Section~2.3]{Suk2011tensor} construct large
sets of invariants and remove zeros, duplicates, products, and linear
combinations. They call the remaining invariants \emph{irreducible}, but do
not formulate or prove completeness of the full contraction family. They
also distinguish irreducibility from independence and warn that their finite
search may miss further irreducible invariants. Langbein and Hagen
\cite[Section~2.3]{langbein2009generalization} use Jacobian rank to formulate a search process through the space of invariants. They apply random moment values and evaluate the rank numerically. Their derivative test addresses independence, but they do not prove that the contraction family generates every invariant polynomial. 

Bujack et al.~\cite[Conjecture~1]{bujack2022systematic} make this question
explicit: do all rank-zero contractions of moment-tensor products form a
complete set of rotation and reflection invariants? They state it as a
conjecture and make their completeness claims conditional on it. The same
conjecture appears in the later work on flexible bases from irreducible
tensors~\cite[Section~3.4]{bujack2025flexible}, and so an explicit mathematical proof of the conjecture would contribute to the solidity of this line of work.

In this work we prove this completeness conjecture for three-dimensional scalar moment tuples. We also connect completeness to \textbf{algebra generation} and
\textbf{discriminability}. Since completeness shows that every invariant polynomial is a finite linear
combination of complete contractions, the full tensor moment invariant family
generates the invariant polynomial algebra. This implies algebraic
completeness: every invariant polynomial is algebraically dependent on
the contraction family.
We further prove that equal values of all contractions imply that one
common rotation or reflection relates the entire set of underlying moment tuples.
This discriminability statement holds also when moments vanish or have
additional symmetries; Bujack et al.~\cite{bujack2022systematic} demonstrated that these are crucial cases for analyzing minimality.

The result establishes the three properties for the full contraction family, giving a rigorous foundation for using the tensor method to generate
moment invariants. In this work we do not address independence and minimality of a set of invariants, nor the topic of how one might construct such a set.

\section{Background}\label{sec:background}
\subsection{Moments as tensors}
Let $V=\mathbb R^3$ with its Euclidean inner product. The notation $V^{\otimes r}$ means the space of rank-$r$ tensors\footnote{Here ``rank'' is used in the sense of tensor order, i.e., the number of tensor indices, and should not be confused with tensor rank in the usual applied-mathematics sense of the minimal number of rank-one tensors needed to represent a tensor.}. Given $x \in V$ and $r \in \mathbb{N}$, define $x^{\otimes r} \in V^{\otimes r}$ by $\left(x^{\otimes r}\right)_{i_1\cdots i_r} := x_{i_1}\cdots x_{i_r}$, where $i_1,\ldots,i_r\in\{1,\ldots,d\}$ and $d=\dim V$ (here $d=3$). We use the convention that $x^{\otimes 0}=1$. For a real scalar field
$f$ with finite absolute moments through order $\ell$, its raw moment tensor
of order $r$ is
\begin{equation}\label{eq:moments}
 M^{(r)}[f]=\int_{V}x^{\otimes r}f(x)\,dx,
 \qquad r=0,\ldots,\ell.
\end{equation}
In Cartesian coordinates,
\begin{equation}
 M^{(r)}_{i_1\ldots i_r}[f]
 =\int_{V}x_{i_1}\cdots x_{i_r}f(x)\,dx.
\end{equation}
Note that $M^{(0)}$ is a scalar; $M^{(1)}$ is a vector, and so on.
$\operatorname{Sym}^r(V)$ is the subspace  of tensors unchanged by any
permutation of their indices. We have
$M^{(r)}\in\operatorname{Sym}^r(V)$ because the factors in each coordinate
monomial commute. 
To study the change of quantities under rotations and reflections, we choose $Q \in O(3)$, where $O(3) := \{Q \in \mathbb{R}^{3 \times 3} : Q^T Q = I\}$, and define
$(Q\cdot f)(x)=f(Q^{-1}x)$. The change of variables $x=Qy$, with
$|\det Q|=1$, gives
\begin{equation}\label{eq:moment-equivariance}
 M^{(r)}[Q\cdot f]=Q^{\otimes r}M^{(r)}[f]:=\sum_{j_1,\ldots,j_r=1}^3 Q_{i_1j_1}\cdots Q_{i_rj_r} M^{(r)}_{j_1\cdots j_r}[f].
\end{equation}
This transformation law is the basis of the tensor approach to moment
invariants~\cite{langbein2009generalization,Suk2011tensor}.
Central moments obey the same law when the centering operation is defined
and equivariant. Translation and scale normalization are distinct operations, and here we consider only $O(3)$.

We collect the tensors into the finite-dimensional space
\begin{equation}\label{eq:moment-space}
 W_\ell=\bigoplus_{r=0}^{\ell}\operatorname{Sym}^r(V),
 \qquad \operatorname{Sym}^0(V)=\mathbb R.
\end{equation}
An element $M=(M^{(0)},\ldots,M^{(\ell)})$ is treated as a tuple of symmetric
tensors. The direct-sum symbol $\bigoplus$ means precisely this collection:
each order has its own component, and addition and scalar multiplication
are performed component by component. A \emph{representation} is a group
action by linear maps; here those maps are the tensor transformations
in~\eqref{eq:moment-equivariance}. Polynomial identities are proved on all of $W_\ell$ and hence hold
for moment tuples arising from fields which can carry their own nonzero tensor rank. We do not assume that every abstract
tuple is realizable by any particular field; we prove completeness with respect to the moment tuples characterizing the field.
The same orthogonal matrix acts on every tensor in the tuple. Namely,
\[
Q\circledast M
=
\left(
M^{(0)},
QM^{(1)},
Q^{\otimes 2}M^{(2)},
\ldots,
Q^{\otimes \ell}M^{(\ell)}
\right).
\]
The \emph{orbit} $O(3)\circledast M$ under the group $O(3)$ is the set of all tuples obtainable from it by these allowed
transformations:
\begin{equation}\label{eq:orbit}
 O(3)\circledast M=\{Q\circledast M:Q\in O(3)\}.
\end{equation}
Therefore two tuples belong to the same orbit exactly when a single rotation-reflection takes one to the other. The tensor $M^{(r)}$ is the object denoted
${}^{r}M$ in the tensor-moment notation of
Bujack et al.~\cite{bujack2017tensor,bujack2022systematic}; the tuple $M$ collects all of them.

\subsection{Products and complete contractions}
The tensor product places the indices of its factors alongside one another.
For example, $(A\otimes B)_{ijkl}=A_{ij}B_{kl}$ for rank-two tensors.
A \emph{contraction} of two tensor slots $i \neq j$ is obtained by pairing those slots with the Euclidean inner product $\delta_{ij}$. In Cartesian coordinates, this amounts to identifying the corresponding indices and summing over their common value.
 A \emph{complete contraction} pairs every index and therefore
produces a scalar. Indices within the same factor may be paired, and tensor factors
may be repeated. These are the total traces used in the tensor generator
approach~\cite{langbein2009generalization,Suk2011tensor}.

More precisely, let $r_1,\ldots,r_d\in\{1,\ldots,\ell\}$ and
$N=r_1+\cdots+r_d$. For even $N$, write $\mathcal P_2(N)$ for the set of
partitions of $\{1,\ldots,N\}$ into unordered pairs. For
$\pi\in\mathcal P_2(N)$, define
\begin{equation}\label{eq:contraction}
 I_\pi(M):=\sum_{i_1,\ldots,i_N=1}^{3}
 \left(\prod_{\{p,q\}\in\pi}\delta_{i_pi_q}\right)
 \left(M^{(r_1)}\otimes\cdots\otimes M^{(r_d)}\right)_{i_1\ldots i_N}.
\end{equation}
There is no pairing for odd $N$. For $N=0$, the empty contraction is $1$.
We include arbitrary nonnegative powers of the scalar $M^{(0)}$ as factors.
Let $\mathcal{C}_\ell$ denote the resulting family over all finite products
and all pairings. Namely, the complete-contraction family is
\[
\mathcal C_\ell
:=
\left\{
\left(M^{(0)}\right)^a
I_{\pi}^{\,r_1,\ldots,r_d}
\;:\;
\begin{array}{l}
a\in\mathbb Z_{\geq 0},\\[2pt]
d\in\mathbb Z_{\geq 1},\\[2pt]
r_1,\ldots,r_d\in\{1,\ldots,\ell\},\\[2pt]
N=r_1+\cdots+r_d\ \text{is even},\\[2pt]
\pi\in P_2(N)
\end{array}
\right\}
\cup
\left\{
\left(M^{(0)}\right)^a
:
a\in\mathbb Z_{\geq0}
\right\}.
\]
The products allow repeated factors and factors of different
tensor orders, with no bound on their number. Multiplying two members of $\mathcal{C}_\ell$ gives another
member by taking the disjoint union of their pairings.

A \emph{polynomial invariant} is a polynomial function $F:W_\ell\to\mathbb R$ in the coordinate entries of the tensor components $M^{(0)},\ldots,M^{(\ell)}$ that is unchanged under the $O(3)$ action.  That is,
\[
F(Q\circledast M)=F(M)
\qquad
\text{for all }Q\in O(3),\ M\in W_\ell.
\]

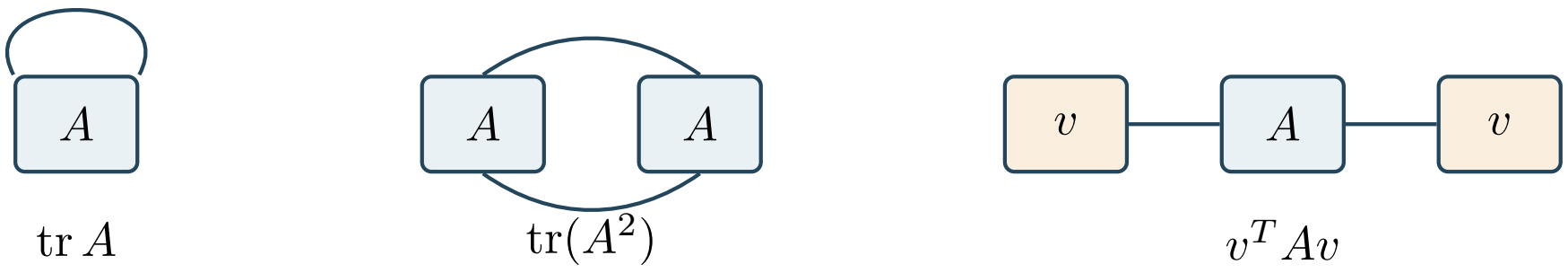
\begin{figure}
\centering
\begin{tikzpicture}[x=1cm,y=1cm,thick,
 tensor/.style={draw=ink,fill=bluewash,rounded corners=2pt,minimum width=9mm,minimum height=7mm},
 every node/.style={font=\small},line/.style={draw=ink}]
 \node[tensor] (a) at (0,0) {$A$};
 \draw[line] (a.north west) .. controls (-.8,1.0) and (.8,1.0) .. (a.north east);
 \node at (0,-.85) {$\operatorname{tr}A$};
 \node[tensor] (b) at (3.0,0) {$A$};
 \node[tensor] (c) at (4.6,0) {$A$};
 \draw[line] (b.north) to[out=35,in=145] (c.north);
 \draw[line] (b.south) to[out=-35,in=-145] (c.south);
 \node at (3.8,-.85) {$\operatorname{tr}(A^2)$};
 \node[tensor,fill=orangewash] (v) at (7.3,0) {$v$};
 \node[tensor] (d) at (8.9,0) {$A$};
 \node[tensor,fill=orangewash] (w) at (10.5,0) {$v$};
 \draw[line] (v.east)--(d.west);
 \draw[line] (d.east)--(w.west);
 \node at (8.9,-.85) {$v^TAv$};
\end{tikzpicture}
\caption{Complete contractions as diagrams. A box represents a tensor factor
and a line pairs two of its index slots using $\delta_{ij}$. A loop contracts
two slots of the same factor. There are no free slots, so each diagram is a
scalar. The mixed contraction on the right retains information about the
relative orientation of $v$ and $A$.}
\label{fig:contractions}
\end{figure}

Every member of $\mathcal{C}_\ell$ is a polynomial invariant. Each
paired index contributes the identity
\begin{equation}\label{eq:metric-invariance}
 \sum_{i=1}^3Q_{ia}Q_{ib}=\delta_{ab},
\end{equation}
which removes the two transformation matrices on that pair. Repeating this
for all pairs leaves the original contraction. For a vector $v$ and a
symmetric matrix $A$, familiar examples are
\begin{equation}\label{eq:examples}
 v_iv_i=\|v\|^2,\qquad A_{ii}=\operatorname{tr}A,\qquad
 A_{ij}A_{ji}=\operatorname{tr}(A^2),\qquad v_iA_{ij}v_j=v^TAv.
\end{equation}
Repeated indices are summed from $1$ to $3$. Figure~\ref{fig:contractions}
illustrates how the pattern of pairings determines the scalar.

\subsection{Generation, algebraic completeness, and discriminability}
The word ``complete'' has been used for different properties in the literature.
We therefore specify the meaning of our terms precisely. Write the set of invariant polynomials as 
$\mathcal A_\ell=\mathbb R[W_\ell]^{O(3)}$ for all real polynomial functions
of the moment entries that satisfy $F(Q\circledast M)=F(M)$.
This is an \emph{algebra}: sums, products, and real scalar multiples of its
members are again members. Let $\mathcal B$ be a family in $\mathcal A_\ell$.
The family may be infinite, but each expression below uses only finitely many members.

\paragraph{Polynomial algebra generation.}
The family generates $\mathcal A_\ell$ if every $F\in\mathcal A_\ell$ has
an expression
\begin{equation}\label{eq:generation-definition}
 F=P(B_1,\ldots,B_m),\qquad B_j\in\mathcal B,
\end{equation}
where $P$ is a polynomial with real coefficients. Only addition,
multiplication, and real constants are required. We write this as
$\mathcal A_\ell=\mathbb R[\mathcal B]$.

\paragraph{Algebraic dependence on a family.}
An invariant polynomial $F\in\mathcal A_\ell$ is \emph{algebraically dependent
on $\mathcal B$} if it satisfies a polynomial equation
\begin{equation}\label{eq:algebraic-dependence}
 P(F,\mathcal B)=0.
\end{equation}
Here $P$ is a polynomial with real coefficients, and $P(F,\mathcal B)$
abbreviates $P(F,B_1,\ldots,B_m)$ for finitely many $B_j\in\mathcal B$.
When $P(t,B_1,\ldots,B_m)$ is viewed as a polynomial in $t$, at least one
coefficient of a positive power of $t$ must be a nonzero polynomial function
on $W_\ell$; this excludes relations among the selected invariants alone
that say nothing about $F$. Dependence does not require an explicit
polynomial formula for $F$.

\paragraph{Algebraic independence.}
An invariant polynomial $F$ is \emph{algebraically independent of
$\mathcal B$} if it is not algebraically dependent on $\mathcal B$.
A family $\mathcal B$ is \emph{algebraically independent} if each member
$B\in\mathcal B$ is algebraically independent of the remaining family
$\mathcal B\setminus\{B\}$.

\paragraph{Algebraic completeness.}
We call $\mathcal B$ \emph{algebraically complete} if every invariant
polynomial $F\in\mathcal A_\ell$ is algebraically dependent on $\mathcal B$.

\paragraph{Discriminability.}
The family is discriminative if its values distinguish different orthogonal
orbits:
\begin{equation}\label{eq:separation-goal}
 \bigl[B(M)=B(\widetilde M)\text{ for every }B\in\mathcal B\bigr]
 \quad\Longleftrightarrow\quad
 \widetilde M=Q\circledast M\text{ for some }Q\in O(3).
\end{equation}
This is also called \emph{separation of orbits}. The same $Q$ must transform
all tensors in the moment tuple. Generation and separation are distinct notions even
when every selected descriptor is polynomial; this distinction is studied
systematically in invariant theory~\cite[Section~1]{kemper2009separating}.
We prove the required implications in Section~\ref{sec:separation}.

\subsection{The First Fundamental Theorem}
The classical result needed in the proof describes tensors that themselves
remain unchanged under every orthogonal transformation. Goodman and Wallach
state it as Theorem~5.3.3 on printed page~249 
\cite{goodman2009symmetry}. We reproduce its orthogonal case, omitting only
the alternative ``or $\operatorname{Sp}(V)$'' from the first sentence.
Their $V$ is a finite-dimensional \emph{complex} vector space with a
nondegenerate symmetric bilinear form $\omega$. A bilinear form is linear
in each argument; symmetric means $\omega(u,v)=\omega(v,u)$; nondegenerate
means that $\omega(u,v)=0$ for all $v$ forces $u=0$.
In orthonormal coordinates it is $\omega(u,v)=\sum_i u_i v_i$, without
complex conjugation. The group $O(V)$ consists of invertible linear maps
preserving this form.

\begin{theorem}[Goodman and Wallach, Theorem 5.3.3, orthogonal case]\label{fft}
Let $G$ be $O(V)$. Then $(V^{\otimes m})^G=0$ if $m$ is odd, and
\begin{equation}
 (V^{\otimes2k})^G=\operatorname{Span}
 \{\sigma_{2k}(s)\theta_k:s\in S_{2k}\}.
\end{equation}
\end{theorem}

Here $(V^{\otimes m})^G$ is the \emph{fixed tensor space}: the tensors $C$
such that $Q_g^{\otimes m}C=C$ for every $g\in G$ represented by matrix $Q_g$. Equality to $0$ means that
only the zero tensor is fixed. The integer $m$ is the number of tensor indices. When
$m=2k$, $S_{2k}$ is the set of all permutations of these indices, and
$\sigma_{2k}(s)$ rearranges the tensor factors according to $s$.
For an orthonormal basis $\{e_i\}$, the metric tensor and its power are
\begin{equation}
 \theta=\sum_{i=1}^{\dim V}e_i\otimes e_i,\qquad
 \theta_k=\theta^{\otimes k}.
\end{equation}
The entries of $\theta$ are $\delta_{ij}$: one when $i=j$ and zero otherwise.
Thus $\theta_k$ pairs consecutive indices. Permuting those indices gives all
possible pairings. $\operatorname{Span}$ means finite linear
combinations, over $\mathbb C$. It does not assert independence.

\paragraph{Real tensors.}
The quoted theorem uses complex tensors. Its real counterpart follows from
Goodman and Wallach~\cite[Proposition~1.7.7 and Section~3.3.4]{goodman2009symmetry}: a tensor
fixed by all real orthogonal matrices is also fixed by all complex orthogonal
matrices, which satisfy $Q^TQ=I$ without conjugation.
The cited argument passes from real rotations to complex rotations;
adjoining a real reflection gives the full orthogonal group. 
The pairing tensors have real entries, so taking real parts of their
coefficients gives the specialization needed in this work:
\begin{equation}\label{eq:fft-background}
 \begin{aligned}
 ((\mathbb R^3)^{\otimes m})^{O(3)}&=\{0\} &&(m\text{ odd}),\\
 ((\mathbb R^3)^{\otimes2k})^{O(3)}
 &=\operatorname{span}_{\mathbb R}
 \{\sigma_{2k}(s)\theta_k:s\in S_{2k}\}. &&
 \end{aligned}
\end{equation}

\section{Proof of the Conjecture}\label{sec:proof}
We prove the contraction statement on the full space $W_\ell$.

\newcommand{\proofstep}[1]{\par\medskip\noindent\textbf{#1}\par\nopagebreak[4]}
\begin{theorem}\label{thm:contractions}
Let \(V=\mathbb{R}^3\) with its standard Euclidean inner product, and let
\begin{equation}
    M^{(r)}\in \operatorname{Sym}^r(V), \qquad r=0,\dots,\ell,
\end{equation}
be the components of an arbitrary tuple
\(M\in W_\ell=\bigoplus_{r=0}^{\ell}\operatorname{Sym}^r(V)\),
with \(\operatorname{Sym}^0(V)=\mathbb R\), transforming under \(O(3)\) by
\begin{equation}\label{action}
Q\cdot M^{(r)} = Q^{\otimes r}M^{(r)}, \qquad Q\in O(3).
\end{equation}
Here \(Q^{\otimes0}\) is the identity on the scalar \(M^{(0)}\).
Let
\begin{equation}
F(M)=F(M^{(0)},M^{(1)},\dots,M^{(\ell)})
\end{equation}
be a polynomial invariant, meaning
\begin{equation}\label{invPoly}
F(Q\cdot M)=F(M)
\end{equation}
for every \(Q\in O(3)\) and every \(M\in W_\ell\). Then \(F\) is a finite linear combination of complete rank-zero contractions of products of the tensors \(M^{(r)}\), including scalar factors and the empty contraction.
\end{theorem}

\begin{proof}
We prove the result in five steps.

\medskip

\noindent
\proofstep{High-level idea.}
\begin{enumerate}
    \item 
A polynomial can be decomposed into pieces that are homogeneous in each tensor \(M^{(r)}\) simply by collecting all terms with the same orders. 
For an invariant polynomial, each multihomogeneous part is invariant.
    \item
A multihomogeneous component can be written as a contraction of the outer tensor product of the involved moment tensors with a coefficient tensor of the same rank.
    \item
For the component to be invariant, this coefficient tensor must be invariant.
    \item
By the First Fundamental Theorem for the orthogonal group, every such invariant tensor is a linear combination of tensors built only from pairwise contractions of Kronecker deltas. 
    \item
Substituting the linear combination back into the polynomial shows that the invariant is a linear combination of complete contractions.
\end{enumerate}
\medskip

\noindent
\proofstep{Step 1: Multihomogeneous decomposition.}
First expand $F$ in powers of $M^{(0)}$. Since this scalar is unchanged by
$Q$, comparison of its coefficients in \eqref{invPoly} shows that each
coefficient is an invariant polynomial in $M^{(1)},\ldots,M^{(\ell)}$.
It is enough to prove the result for these coefficients and then restore
the scalar powers. For steps 1--5, let $F$ denote one such coefficient;
thus it does not depend on $M^{(0)}$. No division by $M^{(0)}$ is needed. Since \(F\) is a polynomial in the entries of the finitely many tensors
\begin{equation}
M^{(1)},\dots,M^{(\ell)},
\end{equation}
it has a unique decomposition into multihomogeneous components~\cite{miller2005combinatorial}:
\begin{equation}\label{multihom}
F=\sum_{\alpha} F_{\alpha},
\end{equation}
where
\begin{equation}
\alpha=(\alpha_0,\alpha_1,\dots,\alpha_\ell)\in \mathbb{Z}_{\geq0}^{\ell+1},\qquad \alpha_0=0,
\end{equation}
is a multi-index and \(F_{\alpha}\) is a homogeneous polynomial of degree \(\alpha_r\) in the entries of \(M^{(r)}\).
This means that each monomial contains exactly $\alpha_r$ entries of
$M^{(r)}$. For example, when $\ell=2$,
$\|M^{(1)}\|^2+\operatorname{tr}M^{(2)}$ has components of multidegrees
$(0,2,0)$ and $(0,0,1)$.

The invariance of the polynomial leads to
\begin{equation}\label{split}
\sum_{\alpha} F_{\alpha}(Q\cdot M) 
\overset{\eqref{multihom}}{=} F(Q\cdot M)
\overset{\eqref{invPoly}}{=} F(M)
\overset{\eqref{multihom}}{=}\sum_{\alpha}F_{\alpha}(M).
\end{equation}
The \(O(3)\) action~\eqref{action} preserves the tensor rank \(r\), so the action does not mix \(M^{(r)}\) with \(M^{(s)}\) for \(r\neq s\). Therefore the multidegree \(\alpha\) is preserved by the group action and both sides of~\eqref{split} are decompositions into multihomogeneous components of the same multidegrees. By uniqueness of the multihomogeneous decomposition, each component must agree separately:
\begin{equation}
F_{\alpha}(Q\cdot M)=F_{\alpha}(M)
\end{equation}
for every \(\alpha\) and every \(Q\in O(3)\).

It is therefore enough to prove the theorem for a single multihomogeneous invariant \(F_{\alpha}\).

\medskip

\noindent
\proofstep{Step 2: Identify a multihomogeneous component as a tensor contraction.}
Fix a multidegree
\begin{equation}
\alpha=(\alpha_0,\alpha_1,\dots,\alpha_\ell),\qquad \alpha_0=0.
\end{equation}
Thus \(F_\alpha\) is homogeneous of degree \(\alpha_r\) in the entries of
\(M^{(r)}\). Set
\begin{equation}
N:=\sum_{r=1}^{\ell}r\alpha_r.
\end{equation}
If \(N=0\), then \(F_\alpha\) is constant and is already a multiple of the
empty contraction. We may therefore assume \(N>0\).

For this step, abbreviate the tensor product by
\begin{equation}\label{productAbbreviation}
T_\alpha(M):=\bigotimes_{r=1}^{\ell}
\left(M^{(r)}\right)^{\otimes\alpha_r}.
\end{equation}
Every monomial of \(F_\alpha\) is a product containing exactly
\(\alpha_r\) entries of each \(M^{(r)}\). These products are entries of
\(T_\alpha(M)\). Collecting the polynomial coefficients into a tensor
\(A\in V^{\otimes N}\) therefore gives
\begin{equation}
F_\alpha(M)=\langle A,T_\alpha(M)\rangle.
\end{equation}
Here the inner product is the sum of the products of corresponding Cartesian
entries. The initial tensor \(A\) need not be unique.

Each \(M^{(r)}\) is symmetric, and exchanging its identical copies leaves
the tensor product unchanged. Consequently,
\begin{equation}\label{coefficientSpace}
T_\alpha(M)\in\mathcal C_\alpha
:=\bigotimes_{r=1}^{\ell}
\operatorname{Sym}^{\alpha_r}\left(\operatorname{Sym}^r(V)\right)
\subseteq V^{\otimes N}.
\end{equation}
This subspace consists of tensors symmetric within the \(r\) indices of each
rank-\(r\) factor and under permutations of the \(\alpha_r\) factors of that
rank. A factor with \(\alpha_r=0\) is interpreted as \(\mathbb R\).
Let \(P_\alpha\) be the orthogonal projection onto \(\mathcal C_\alpha\):
it keeps the component in this subspace and removes its perpendicular
component. Equivalently, it averages over the within-factor permutations
and the exchanges of factors of the same rank.
Set \(C_\alpha=P_\alpha A\). Since orthogonal projection can be moved
between the two arguments of the inner product and \(T_\alpha(M)\) is fixed under the projection
\begin{equation}\label{projectedCoefficient}
\begin{aligned}
\langle C_\alpha,T_\alpha(M)\rangle
&=\langle P_\alpha A,T_\alpha(M)\rangle\\
&=\langle A,P_\alpha T_\alpha(M)\rangle
=\langle A,T_\alpha(M)\rangle=F_\alpha(M).
\end{aligned}
\end{equation}

The coefficient tensor \(C_\alpha\) is unique within \(\mathcal C_\alpha\).
To see this, suppose \(D\in\mathcal C_\alpha\) satisfies
\(\langle D,T_\alpha(M)\rangle=0\) for every \(M\).
Choose an orthonormal basis \(e_{r,1},\ldots,e_{r,d_r}\) of
\(\operatorname{Sym}^r(V)\), where \(d_r=\binom{r+2}{2}\).
We can obtain it from the Cartesian basis by summing the distinct
permutations of each basis tensor and dividing by the square root of their
number. For \(r=2\), these tensors are
\begin{equation}\label{cartesianBasis}
e_i\otimes e_i\quad(1\leq i\leq3),\qquad
\frac{e_i\otimes e_j+e_j\otimes e_i}{\sqrt2}\quad(1\leq i<j\leq3).
\end{equation}
The coordinates of \(M^{(2)}\) in this basis are \(M^{(2)}_{ii}\) and
\(\sqrt2 M^{(2)}_{ij}\).

Write \(M^{(r)}=\sum_jx_{r,j}e_{r,j}\). A basis of \(\mathcal C_\alpha\) is
\begin{equation}\label{coefficientBasis}
B_\beta=\bigotimes_{r=1}^{\ell}
\operatorname{sym}\left(\bigotimes_{j=1}^{d_r}
 e_{r,j}^{\otimes\beta_{r,j}}\right),\qquad
\sum_{j=1}^{d_r}\beta_{r,j}=\alpha_r,\quad
\beta_{r,j}\in\mathbb Z_{\geq0}.
\end{equation}
Here \(\operatorname{sym}\) means averaging over permutations of the
\(\alpha_r\) whole factors \(e_{r,j}\). Each \(\beta\) records their
multiplicities. Different multiplicities have disjoint supports in the product
basis, and symmetry requires equal coefficients on permutations of the same
factors. These averages therefore form a basis, though not generally an
orthonormal one.

Writing \(D=\sum_\beta d_\beta B_\beta\), we obtain
\begin{equation}\label{monomialUniqueness}
0=\langle D,T_\alpha(M)\rangle
=\sum_\beta d_\beta\prod_{r=1}^{\ell}\prod_{j=1}^{d_r}
x_{r,j}^{\beta_{r,j}}
\qquad\text{for all real }x_{r,j}.
\end{equation}
Indeed, symmetrization does not change the pairing with a tensor power.
Distinct \(\beta\) give distinct monomials, so every \(d_\beta=0\).
Therefore \(D=0\). Applying this to the difference of two coefficient tensors
proves uniqueness of \(C_\alpha\) in \(\mathcal C_\alpha\).

Since both tensors belong to \(V^{\otimes N}\), we can number their indices
directly by \(i_1,\ldots,i_N\). In Cartesian coordinates,
\begin{equation}\label{tensorProductIndex}
F_\alpha(M)
=\sum_{i_1,\ldots,i_N=1}^{3}
(C_\alpha)_{i_1\cdots i_N}
\bigl(T_\alpha(M)\bigr)_{i_1\cdots i_N}.
\end{equation}
Equivalently,
\begin{equation}\label{tensorProduct}
F_\alpha(M)
=
\left\langle
C_\alpha,\,
\bigotimes_{r=1}^{\ell}
\left(M^{(r)}\right)^{\otimes\alpha_r}
\right\rangle.
\end{equation}

\proofstep{Step 3: The coefficient tensor \(C_\alpha\) is \(O(3)\)-invariant.}

Viewing an invariant polynomial of moments  as the inner product of a coefficient tensor with the product of moment tensors, the action of the symmetry group on the tensors can be transferred into a (transposed) action on the coefficient tensor; from this and the uniqueness of the coefficients above, the coefficient tensor must therefore remain invariant. In equations,
for \(Q\in O(3)\),
\begin{equation}\label{productTransformation}
\bigotimes_{r=1}^{\ell}
\left(Q^{\otimes r}M^{(r)}\right)^{\otimes\alpha_r}
=
Q^{\otimes N}
\bigotimes_{r=1}^{\ell}
\left(M^{(r)}\right)^{\otimes\alpha_r}.
\end{equation}
Therefore
\begin{equation}
\begin{aligned}
\left\langle
(Q^{-1})^{\otimes N}C_\alpha,\bigotimes_{r=1}^{\ell} \left(M^{(r)}\right)^{\otimes\alpha_r}
\right\rangle
&\overset{\text{orth.}}{=}
\left\langle
C_\alpha,Q^{\otimes N}\bigotimes_{r=1}^{\ell} \left(M^{(r)}\right)^{\otimes\alpha_r}
\right\rangle
\\
&\overset{\eqref{productTransformation}}{=}
\left\langle
C_\alpha,
\bigotimes_{r=1}^{\ell}
\left(Q^{\otimes r}M^{(r)}\right)^{\otimes\alpha_r}
\right\rangle
\\
&\overset{\eqref{tensorProduct}}{=}
F_\alpha(Q\cdot M)
\\
&\overset{\text{invariance}}{=}
F_\alpha(M)
\\
&\overset{\eqref{tensorProduct}}{=}
\left\langle
C_\alpha,\bigotimes_{r=1}^{\ell} \left(M^{(r)}\right)^{\otimes\alpha_r}
\right\rangle.
\end{aligned}
\end{equation}

The action \(Q^{\otimes N}\) preserves the subspace
\(\mathcal C_\alpha\): it preserves the symmetry within each copy of
\(M^{(r)}\) and the symmetry among the \(\alpha_r\) identical copies.
Hence also
\begin{equation}
(Q^{-1})^{\otimes N}C_\alpha
\in\mathcal C_\alpha.
\end{equation}

Since the two tensors \(C_\alpha\) and
\((Q^{-1})^{\otimes N}C_\alpha\) produce the same polynomial $F_\alpha(M)$ and both lie in $\mathcal C_\alpha$,
the uniqueness proved in Step 2 shows that they must be equal:
\begin{equation}
(Q^{-1})^{\otimes N}C_\alpha=C_\alpha.
\end{equation}
Since this holds for every \(Q\in O(3)\), \(C_\alpha\) must be $O(3)$-invariant.

\medskip

\noindent
\proofstep{Step 4: Apply the First Fundamental Theorem for \(O(3)\).}

By the First Fundamental Theorem for the orthogonal group,
\eqref{fft}, in its real form~\eqref{eq:fft-background}, the space of \(O(3)\)-invariant tensors satisfies
\begin{equation}
\left(V^{\otimes N}\right)^{O(3)}=0
\qquad\text{if \(N\) is odd}.
\end{equation}
Hence, if \(N\) is odd, then \(C_\alpha=0\), and therefore
\(F_\alpha=0\). We may thus assume that
\begin{equation}
N=2k.
\end{equation}
In this case, \eqref{fft} gives
\begin{equation}\label{e:fft}
\left(V^{\otimes 2k}\right)^{O(3)}
=
\operatorname{span}
\left\{
\sigma_{2k}(s)\theta_k
:
s\in S_{2k}
\right\},
\end{equation}
where
\begin{equation}\label{theta}
\theta
:=
\sum_{i=1}^{3}e_i\otimes e_i,
\qquad
\theta_k
:=
\theta^{\otimes k}.
\end{equation}
In Cartesian coordinates, $\theta_{ij}=\delta_{ij}$, and therefore
\begin{equation}\label{thetaComponents}
\begin{aligned}
(\theta_k)_{i_1\cdots i_{2k}}
&=
\delta_{i_1i_2}\,
\delta_{i_3i_4}
\cdots
\delta_{i_{2k-1}i_{2k}}.
\end{aligned}
\end{equation}
For \(s\in S_{2k}\), let
\[
\sigma_{2k}(s):V^{\otimes 2k}\to V^{\otimes 2k}
\]
denote the representation of $s$, i.e., the linear map that permutes the \(2k\) tensor factors according
to \(s\). On basis tensors, the permutation representation acts as~\cite{goodman2009symmetry}
\begin{equation}\label{permutationAction}
\sigma_{2k}(s)
\left(
e_{j_1}\otimes\cdots\otimes e_{j_{2k}}
\right)
=
e_{j_{s^{-1}(1)}}\otimes\cdots\otimes e_{j_{s^{-1}(2k)}},
\end{equation}
equivalently, for the tensor coefficients \(T\in V^{\otimes 2k}\),
\begin{equation}\label{permutationComponents}
\left(\sigma_{2k}(s)T\right)_{i_1\cdots i_{2k}}
=
T_{i_{s(1)}\cdots i_{s(2k)}}.
\end{equation}
Furthermore, let
\begin{equation}\label{permutationPairing}
\pi_s
:=
\left\{
\{s(1),s(2)\},
\{s(3),s(4)\},
\ldots,
\{s(2k-1),s(2k)\}
\right\}.
\end{equation}
be the pairing obtained by applying \(s\) to the
standard pairing
\begin{equation}
\left\{
\{1,2\},
\{3,4\},
\ldots,
\{2k-1,2k\}
\right\}.
\end{equation}

\eqref{fft} states that since \(C_\alpha\in\left(V^{\otimes 2k}\right)^{O(3)}\), there are
coefficients \(d_s\in\mathbb R\) such that
\begin{equation}\label{permutationExpansion}
C_\alpha
=
\sum_{s\in S_{2k}}
d_s\,\sigma_{2k}(s)\theta_k.
\end{equation}
Taking Cartesian coordinates and using the definitions above gives
\begin{eqnarray}\label{permutationToPairings}
\begin{aligned}
(C_\alpha)_{i_1\cdots i_{2k}}
&\overset{\eqref{permutationExpansion}}{=}
\sum_{s\in S_{2k}}
d_s\,
\left(\sigma_{2k}(s)\theta_k\right)_{i_1\cdots i_{2k}}
\\
&\overset{\eqref{permutationComponents}}{=}
\sum_{s\in S_{2k}}
d_s\,
(\theta_k)_{i_{s(1)}\cdots i_{s(2k)}}
\\
&\overset{\eqref{thetaComponents}}{=}
\sum_{s\in S_{2k}}
d_s\,
\delta_{i_{s(1)}i_{s(2)}}\,
\delta_{i_{s(3)}i_{s(4)}}
\cdots
\delta_{i_{s(2k-1)}i_{s(2k)}}
\\
&\overset{\eqref{permutationPairing}}{=}
\sum_{s\in S_{2k}}
d_s
\prod_{\{a,b\}\in\pi_s}
\delta_{i_ai_b}.
\end{aligned}
\end{eqnarray}

Several permutations \(s\in S_{2k}\) can produce the same pairing
\(\pi_s\). Grouping all terms corresponding to a fixed pairing into
one coefficient \(c_\pi\in\mathbb R\), we obtain
\begin{equation}\label{delta}
(C_\alpha)_{i_1\cdots i_{2k}}
=
\sum_{\pi\in\mathcal P_2(2k)}
c_\pi
\prod_{\{a,b\}\in\pi}
\delta_{i_ai_b},
\end{equation}
where \(\mathcal P_2(2k)\) denotes the set of all pairings of
\(\{1,\ldots,2k\}\).

\medskip

\noindent
\proofstep{Step 5: Substitute the delta-pairing expansion back into
\(F_{\alpha}\).}

Recall that \(N=2k\). To expand \(T_\alpha(M)\) into individual moment
factors, let \(\nu(r,a,b)\) be the position of the \(b\)-th slot of the
\(a\)-th copy of \(M^{(r)}\), in the order of the tensor product:
\begin{equation}\label{nu}
\begin{aligned}
\nu:
\left\{
(r,a,b):
1\leq r\leq\ell,\;
1\leq a\leq\alpha_r,\;
1\leq b\leq r
\right\}
&\longrightarrow
\{1,\ldots,2k\},
\\
(r,a,b)
&\longmapsto
\sum_{t=1}^{r-1}t\alpha_t
+
(a-1)r
+
b.
\end{aligned}
\end{equation}
Then
\begin{equation}\label{productSlots}
\bigl(T_\alpha(M)\bigr)_{i_1\cdots i_{2k}}
=\prod_{r=1}^{\ell}\prod_{a=1}^{\alpha_r}
M^{(r)}_{i_{\nu(r,a,1)}\ldots i_{\nu(r,a,r)}}.
\end{equation}
Substituting \eqref{delta} and \eqref{productSlots} into
\eqref{tensorProductIndex} gives
\begin{equation}\label{finalContractionExpansion}
\begin{aligned}
F_\alpha(M)
&=\sum_{i_1,\ldots,i_{2k}=1}^{3}
(C_\alpha)_{i_1\cdots i_{2k}}
\bigl(T_\alpha(M)\bigr)_{i_1\cdots i_{2k}}\\
&=\sum_{i_1,\ldots,i_{2k}=1}^{3}
\left(\sum_{\pi\in\mathcal P_2(2k)}c_\pi
\prod_{\{p,q\}\in\pi}\delta_{i_pi_q}\right)
\prod_{r=1}^{\ell}\prod_{a=1}^{\alpha_r}
M^{(r)}_{i_{\nu(r,a,1)}\ldots i_{\nu(r,a,r)}}\\
&=\sum_{\pi\in\mathcal P_2(2k)}c_\pi
\sum_{i_1,\ldots,i_{2k}=1}^{3}
\left(\prod_{\{p,q\}\in\pi}\delta_{i_pi_q}\right)
\prod_{r=1}^{\ell}\prod_{a=1}^{\alpha_r}
M^{(r)}_{i_{\nu(r,a,1)}\ldots i_{\nu(r,a,r)}}.
\end{aligned}
\end{equation}

Since $\pi\in \mathcal{P}_2(2k)$ is a pairing, each integer $1...2k$ appears exactly once in $\{p,q\}\in\pi$ and therefore, each index $i_1...i_{2k}$ appears exactly once in $\delta_{i_pi_q}$.
Since~\eqref{nu} is a bijection between the triples
\[
\left\{
(r,a,b):
1\leq r\leq\ell,\;
1\leq a\leq\alpha_r,\;
1\leq b\leq r
\right\}
\]
and the integers $1,...,2k$, each index $i_1,...,i_{2k}$ also appears exactly once in the tensor product. Together, this shows that $F_\alpha(M)$ is a finite linear combination of complete contractions of the tensor product.

Restoring the powers of $M^{(0)}$ and summing the finitely many
multihomogeneous components proves the statement for the original $F$.
\end{proof}

Theorem~\ref{thm:contractions} establishes
\begin{equation}\label{eq:completeness-goal}
 \mathcal A_\ell=\operatorname{span}_{\mathbb R}\mathcal C_\ell
              =\mathbb R[\mathcal C_\ell].
\end{equation}
The span consists of finite real linear combinations. Each contraction is
invariant, and the theorem expresses every invariant polynomial as such a
combination. Products of contractions are contractions, and the empty
contraction supplies the constant $1$. Thus their span is already the
whole invariant algebra: the contraction family is algebra generating.

\section{From generation to completeness and discriminability}\label{sec:separation}
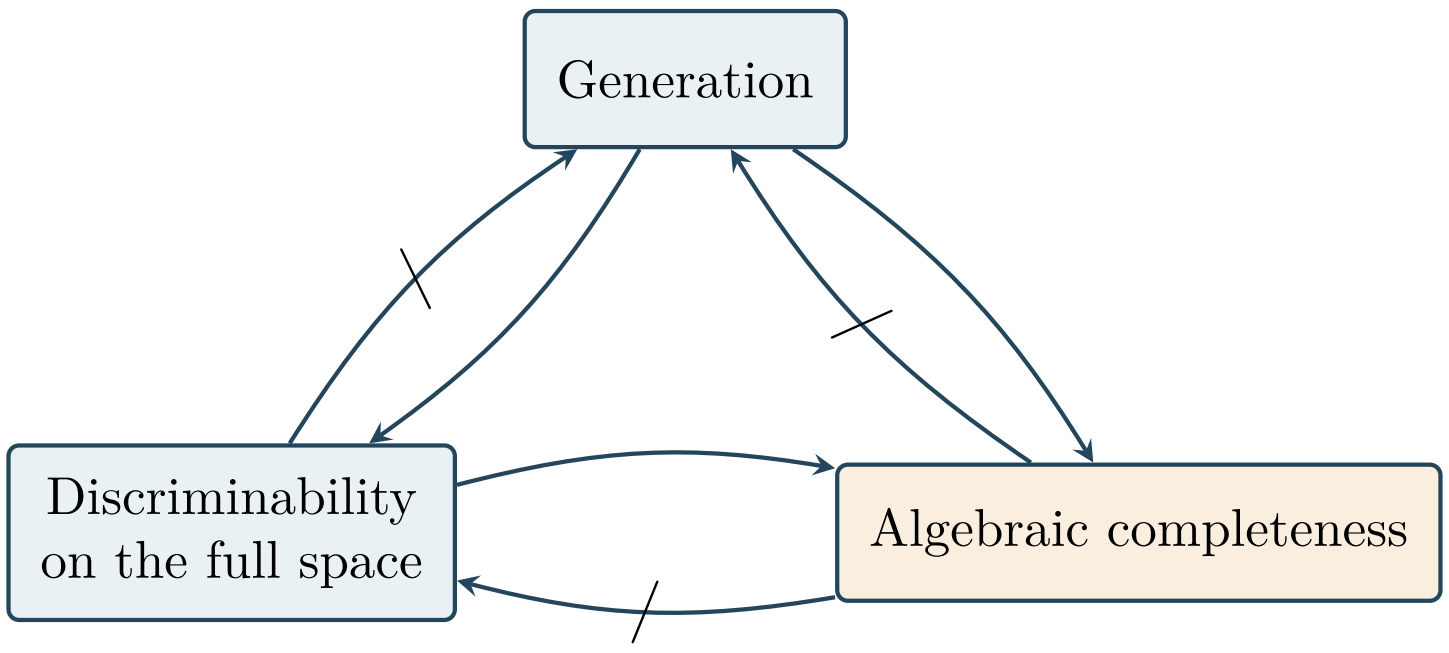
\begin{figure}
\centering
\begin{tikzpicture}[x=1cm,y=1cm,thick,
 property/.style={draw=ink,fill=bluewash,rounded corners=2pt,
                  minimum height=9mm,inner sep=6pt,align=center},
 every node/.style={font=\small},
 implication/.style={->,draw=ink,>=stealth},
 crossed/.style={midway,sloped,font=\large,inner sep=0pt}]
 \node[property] (g) at (0,3) {Generation};
 \node[property] (d) at (-3,0)
       {Discriminability\\on the full space};
 \node[property,fill=orangewash] (c) at (3,0)
       {Algebraic completeness};

 \draw[implication] (g) to[bend left=12] (d);
 \draw[implication] (d) to[bend left=12]
       node[crossed] {$/$} (g);

 \draw[implication] (g) to[bend left=12] (c);
 \draw[implication] (c) to[bend left=12]
       node[crossed] {$/$} (g);

 \draw[implication] (d) to[bend left=12] (c);
 \draw[implication] (c) to[bend left=12]
       node[crossed] {$/$} (d);
\end{tikzpicture}
\caption{Relations between properties of polynomial invariants
on the full finite-dimensional real space of moment tuples under
$O(3)$. Ordinary arrows denote implication; crossed arrows
indicate that the implication fails in general.}
\label{fig:invariant-implications}
\end{figure}

The preceding theorem expresses every invariant polynomial explicitly through contractions. Two consequences follow: algebraic completeness, and
discriminability. We treat all three concepts in relation to each other. Fig~\ref{fig:invariant-implications} provides a visual summary.

\subsection{Generation implies completeness}
\begin{corollary}\label{cor:algebraic-completeness}
Every family generating $\mathcal A_\ell$ is algebraically complete. In particular,
$\mathcal C_\ell$ is algebraically complete.
\end{corollary}
\begin{proof}
For each invariant $F$, generation gives
$F=P(B_1,\ldots,B_m)$. Therefore
\[
 F-P(B_1,\ldots,B_m)=0
\]
is a polynomial equation for $F$ whose leading coefficient is $1$.
Thus $F$ is algebraically dependent on the generating family. Since this
holds for every invariant polynomial $F$, that family is algebraically
complete. The preceding theorem supplies, using contractions, such an expression for every $F$.
\end{proof}

\textbf{Completeness does not imply generation.} The converse fails: a complete set does not necessarily generate an algebra. Already for a scalar $x=M^{(0)}$, the descriptor
$I=x^2$ is algebraically complete for $\mathbb R[x]$: any polynomial
can be written $F(x)=a(I)+xb(I)$ and therefore satisfies
$(F-a(I))^2-Ib(I)^2=0$. But $x$ is not a polynomial in $I$, so $I$ does not algebraically generate $\mathbb{R}[x]$. 

\subsection{Discriminability on the whole tensor space implies completeness}
\begin{theorem}
On the full finite-dimensional real space of moment tuples,
every discriminative family $\mathcal B\subseteq\mathcal A_\ell$
is algebraically complete.
\end{theorem}

\begin{proof}
Choose $B_1,\ldots,B_r\in\mathcal B$ whose Jacobian has maximal
generic rank $r$ among all finite subfamilies of $\mathcal B$,
and let $J=(B_1,\ldots,B_r)$.
On the open set where $DJ$ has rank $r$, maximality gives
\[
dB\in\operatorname{span}\{dB_1,\ldots,dB_r\}
\qquad\text{for every }B\in\mathcal B.
\]
Thus every member of $\mathcal B$ is constant on each connected
local fiber of $J$. By discriminability, points in such a fiber
belong to the same orthogonal orbit.

Let $F\in\mathcal A_\ell$. Since $F$ is invariant, it is also
constant on these fibers. Consequently,
\[
\operatorname{rank}D(B_1,\ldots,B_r,F)=r
\]
generically. By the Jacobian criterion for algebraic independence
in characteristic zero, $B_1,\ldots,B_r$ are algebraically
independent, whereas $B_1,\ldots,B_r,F$ are algebraically dependent.
Hence there is a polynomial relation
\[
\sum_{k=0}^{d}a_k(B_1,\ldots,B_r)F^k=0,
\qquad d\geq1,\qquad
a_d(B_1,\ldots,B_r)\not\equiv0.
\]
Therefore $F$ is algebraically dependent on $\mathcal B$.
Since $F$ was arbitrary, $\mathcal B$ is algebraically complete.
\end{proof}

\textbf{Discriminability does not imply completeness on arbitrary pattern spaces.}
Consider the pattern space
$S=\{(x,e^x):x\in\mathbb R\}$ with the trivial group action.
The polynomial descriptor $I(x,y)=x$ distinguishes all points of $S$.
However, the invariant polynomial $F(x,y)=y$ is not algebraic over $I$.
Indeed, a polynomial relation would give
$\sum_{k=0}^{d}p_k(x)e^{kx}=0$ with $p_d\neq0$.
Dividing by $e^{dx}$ and letting $x\to+\infty$ forces
$p_d(x)\to0$, which is impossible for a nonzero polynomial.
Thus discriminability alone does not imply algebraic completeness
without assumptions on the pattern space.

\textbf{Completeness does not imply discriminability.} For $x=M^{(0)}$, the scalar descriptor $I=x^2$ is algebraically complete
but does not distinguish $x$ from $-x$. An implicit equation can leave
several possible values for an omitted invariant. At exceptional inputs,
its coefficients may even vanish simultaneously. Algebraic completeness
alone therefore does not establish discriminability.

\subsection{Generation implies discriminability}
Using the orbit-separation theorem, we will show that an algebra generating family of invariants is able to discriminate all orthogonal orbits of  patterns.

\textbf{Discriminability does not imply generation.} A discriminative polynomial descriptor need not generate the
algebra. For the same scalar input, $I' =x^3$ distinguishes all real values,
but recovering the invariant polynomial $x$ requires a cube root.
Every polynomial in $I'$ has only powers divisible by three, so $I'$ cannot
be used to generate $x$. These elementary examples explain why the three properties
must be established separately.

\subsubsection{The orbit-separation theorem}
Equality of all complete contractions forces
equality of every polynomial invariant. To pass from this algebraic statement
to equality up to a rotation or reflection, we use a theorem stated explicitly
by Bandeira et al.~\cite[Theorem~A.32, Appendix A.4,
          p.\ 73]{bandeira2023estimation}.
We first give that source's assumptions and terminology, then its exact
one-sentence statement, and finally its meaning for moment tensors.

In that source, $G$ is a compact Lie group acting continuously by orthogonal
transformations on a finite-dimensional real inner-product space
$V=\mathbb R^p$ (Section~1, p.~2). An \emph{action} assigns a linear
transformation to each $g\in G$, consistently with composition and the identity.
Continuity means that the transformed vector varies continuously with $g$.
Orthogonality means that the transformation preserves the inner product.
A Lie group is a group with smooth local coordinates in which
multiplication and inversion are smooth. No differentiation on the group is
needed in our application. For a matrix group, \emph{compactness} means that
every sequence of its matrices has a subsequence converging to a matrix in the
group; in a finite-dimensional matrix space this is equivalent to being closed
and bounded.

The notation $\mathbb R[x]^G$ denotes all real polynomials in the coordinates
$x=(x_1,\ldots,x_p)$ that are unchanged by this action. The term \emph{ring}
refers to their closure under addition, subtraction, and multiplication.
The source says that these polynomials \emph{resolve} $\theta$ when their values
determine $\theta$ up to the action of $G$.

\begin{theorem}[Bandeira et al., Theorem A.32]\label{thm:orbit-separation}
The full invariant ring $\mathbb R[x]^G$ resolves every $\theta\in V$.
\end{theorem}

In expanded notation,
its assertion is
\begin{equation}\label{eq:source-separation}
 \bigl[P(\theta)=P(\widetilde\theta)
       \text{ for every }P\in\mathbb R[x]^G\bigr]
 \quad\Longleftrightarrow\quad
 \widetilde\theta=g\cdot\theta\text{ for some }g\in G.
\end{equation}
Thus ``resolve'' is precisely the discriminability property needed here.
The reverse implication follows from invariance; the theorem supplies the
forward implication. It concerns every vector, including vectors with zero
coordinates or rotational symmetries.

\subsubsection{Translation to the moment tensors}
The source's $V$ describes the \emph{whole input}. In our application it is
$W_\ell$, not the spatial space $\mathbb R^3$ used earlier. The correspondence is
\begin{center}
\renewcommand{\arraystretch}{1.25}
\begin{tabular}{@{}p{0.25\linewidth}p{0.70\linewidth}@{}}
\textbf{Bandeira et al.} & \textbf{Our moment invariants}\\
$x_1,\ldots,x_p$ & Coordinates of moment tuples $M$ \\
$G$ & $O(3)$, the rotations and reflections of physical space.\\
$V=\mathbb R^p$ & $W_\ell$, the space of all retained symmetric moment tensors;
 $p=\sum_{r=0}^{\ell}\binom{r+2}{2}$.\\
$\theta,\widetilde\theta$ & The entire tuples $M,\widetilde M$.\\
$g\cdot\theta$ & $(M^{(0)},QM^{(1)},Q^{\otimes2}M^{(2)},\ldots,
 Q^{\otimes\ell}M^{(\ell)})$ for one $Q\in O(3)$.\\
$\mathbb R[x]^G$ & $\mathbb R[W_\ell]^{O(3)}$, all invariant polynomials in
 the moment entries.\\
Resolving $\theta$ & Determining the entire moment tuple up to one common
 rotation or reflection.\\
\end{tabular}
\end{center}
Here $x_1,\ldots,x_p$ are coordinates of the moment tuple; they are not the
spatial integration variables in~\eqref{eq:moments}. The number
$\binom{r+2}{2}$ is the number of independent entries of a symmetric rank-$r$
tensor in three dimensions. One may choose any orthonormal basis of $W_\ell$
to identify it with the source's $\mathbb R^p$.

The assumptions can be checked directly. The group $O(3)$ is a Lie group;
its two components contain rotations and reflections. It is compact because
$Q^TQ=I$ defines a closed set and every entry of $Q$ has absolute value at most
one. The tensor action is continuous because its entries are polynomials in
the entries of $Q$. Equip $W_\ell$ with the sum of the tensor inner products,
\begin{equation}\label{eq:tuple-inner-product}
 \langle M,N\rangle_{W_\ell}
 =M^{(0)}N^{(0)}+
 \sum_{r=1}^{\ell}\sum_{i_1,\ldots,i_r=1}^{3}
 M^{(r)}_{i_1\ldots i_r}N^{(r)}_{i_1\ldots i_r}.
\end{equation}
Applying~\eqref{eq:metric-invariance} to every index shows that
$\langle Q\cdot M,Q\cdot N\rangle_{W_\ell}=\langle M,N\rangle_{W_\ell}$.
Thus the action on the entire tuple is orthogonal, as required.

\subsection{Discriminability of complete contractions}
The main contribution of this paper is the following corollary, which explicitly states that the moment tensor contractions can discriminate any two patterns that differ by something other than an orthogonal transformation. This shows that methods to remove redundant contractions have a solid foundation as long as that removal preserves generation or separation.

\begin{corollary}[Discriminability of complete contractions]\label{cor:discriminability}
For $M,\widetilde M\in W_\ell$, the following conditions are equivalent:
\begin{enumerate}
 \item Every complete contraction, including the scalar factors, takes the
 same value on $M$ and $\widetilde M$.
 \item Every real polynomial $O(3)$-invariant takes the same value on
 $M$ and $\widetilde M$.
 \item There is one $Q\in O(3)$ such that
 $\widetilde M^{(r)}=Q^{\otimes r}M^{(r)}$ for all $r=0,\ldots,\ell$.
\end{enumerate}
\end{corollary}
\begin{proof}
Theorem~\ref{thm:contractions} gives $1\Rightarrow2$ by expressing
each invariant polynomial as a finite linear combination of contractions.
For $2\Rightarrow3$, apply Theorem~\ref{thm:orbit-separation} with the
correspondence and assumptions checked above. Condition~2 states equality
of all values in the source's full invariant ring. The theorem therefore
gives one $Q\in O(3)$ transforming the entire tuple $M$ into
$\widetilde M$. Finally, $3\Rightarrow1$ is the
invariance of complete contractions.
\end{proof}

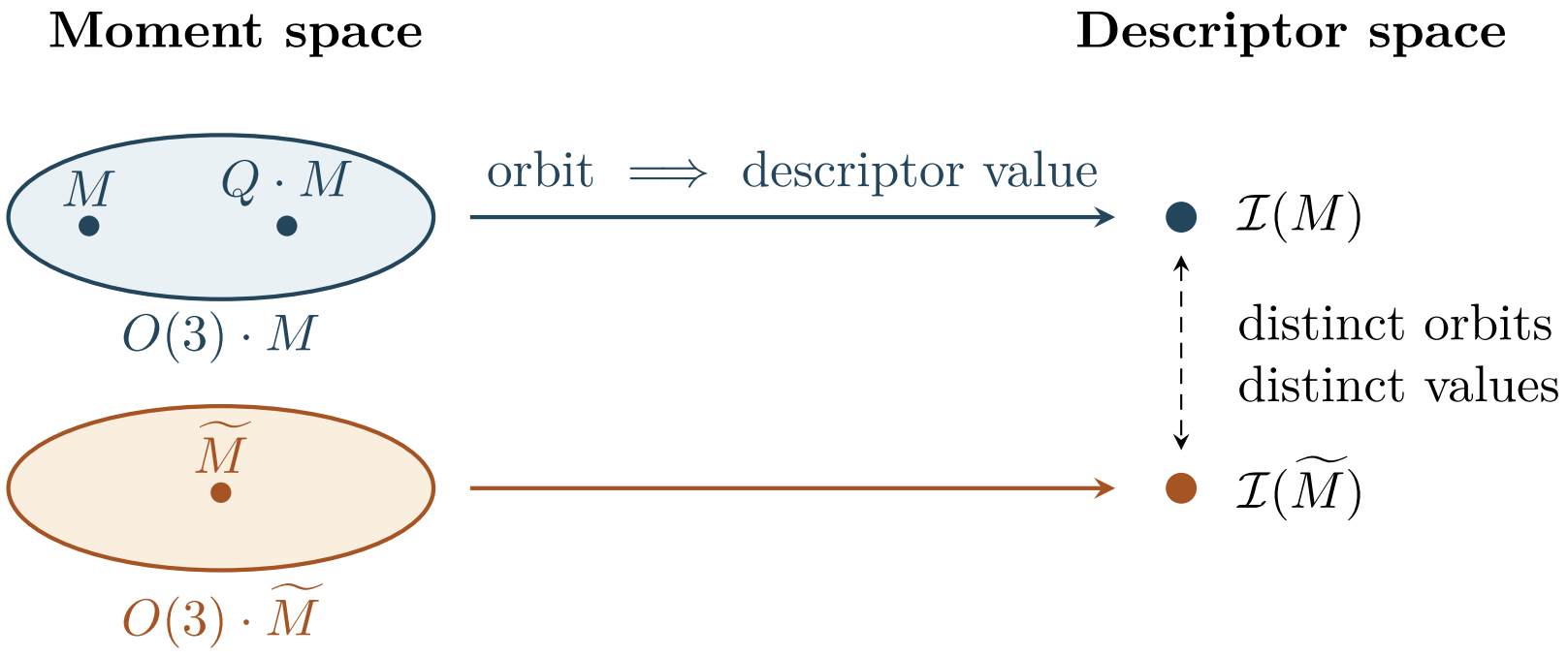
\begin{figure}
\centering
\begin{tikzpicture}[x=1cm,y=1cm,>=stealth,every node/.style={font=\small}]
 \node[font=\small\bfseries] at (1.8,2.15) {Moment space};
 \node[font=\small\bfseries] at (9,2.15) {Descriptor space};
 \draw[thick,ink,fill=bluewash] (1.7,.9) ellipse (1.45 and .56);
 \draw[thick,accent,fill=orangewash] (1.7,-.95) ellipse (1.45 and .56);
 \fill[ink] (.8,.84) circle (2pt) node[above] {$M$};
 \fill[ink] (2.15,.84) circle (2pt) node[above] {$Q\cdot M$};
 \fill[accent] (1.7,-.98) circle (2pt) node[above] {$\widetilde M$};
 \node[ink] at (1.7,.08) {$O(3)\cdot M$};
 \node[accent] at (1.7,-1.82) {$O(3)\cdot\widetilde M$};
 \draw[->,thick,ink] (3.4,.9)--(7.8,.9)
 node[midway,above,align=center] {orbit $\implies$ descriptor value};
 \draw[->,thick,accent] (3.4,-.95)--(7.8,-.95);
 \fill[ink] (8.25,.9) circle (3pt);
 \fill[accent] (8.25,-.95) circle (3pt);
 \node[anchor=west] at (8.5,.9) {$\mathcal I(M)$};
 \node[anchor=west] at (8.5,-.95) {$\mathcal I(\widetilde M)$};
 \draw[<->,densely dashed] (8.25,.64)--(8.25,-.69);
 \node[align=left,anchor=west] at (8.5,-.025) {distinct orbits\\distinct values};
\end{tikzpicture}
\caption{Invariance and discriminability. The map $\mathcal I$ collects the
complete contractions. Invariance makes it constant on each orbit;
algebra generation together with compact-group orbit separation makes
the values on different orbits distinct. The ellipses schematically represent
orbits and do not describe their actual dimension or geometry.}
\label{fig:orbits}
\end{figure}

This proves~\eqref{eq:separation-goal} for $\mathcal B=\mathcal C_\ell$.
All orientations of one moment tuple
produce one descriptor value, and distinct orbits produce different
values. Figure~\ref{fig:orbits} illustrates these two requirements separately.
The conclusion includes tensors with vanishing components or additional
symmetries, since none of the arguments excludes these cases.

Discriminability concerns the retained moment tuple; information lost by
truncating the moment sequence cannot be recovered from its invariants.

\subsection{Formal verification in Lean}

To finish this work, we formalized the main result in Lean~4. The verified statement is slightly more general than the three-dimensional setting previously considered. For every $d>0$, every finite maximum rank $\ell$, and every real polynomial $P$ in the Cartesian components of
\begin{equation}
    M=(M^{(0)},M^{(1)},\ldots,M^{(\ell)}),
    \qquad
    M^{(r)}\in\operatorname{Sym}^r(\mathbb{R}^d),
\end{equation}
whose restriction to the symmetric moment space is invariant under the common action of $O(d)$, Lean verifies the existence of finitely many real coefficients $a_j$ and complete contraction coefficients $c_j$ such that
\begin{equation}
    P(M)=\sum_{j=1}^{J} a_j\, C_{c_j}(M)
\end{equation}
for every symmetric moment tuple $M$. In particular, the verified statement has the following quantifier structure:
\begin{verbatim}
forall {d ell : Nat}, 0 < d ->
forall P : MvPolynomial (MomentCoord d ell) Real,
IsInvariantMomentPolynomial P ->
exists J coefficients descriptors,
forall M : SymmetricMoments d ell,
  evalMomentPolynomial P M =
    sum j, coefficients j * contract (descriptors j) M
\end{verbatim}

\section{Conclusion}\label{sec:conclusion}
The tensor method provides a systematic way to construct moment invariants,
but previously its completeness remained a conjecture. We have now proved it for three-dimensional scalar moment tuples. Every invariant polynomial is a finite linear combination of rank-zero contractions of moment-tensor products, establishing algebra generation and algebraic completeness.

This also answers what information the full contraction family retains.
Equal contraction values mean that one common rotation or reflection relates
the retained moment tuples, even when moments vanish or have additional
symmetries. Thus the construction is also discriminative. With this
foundation established, selecting an independent or minimal list remains
a separate task.

\section*{Acknowledgements}
We thank Pieter Swart, Kei Davis, and Aric Hagberg for their help. This work is published under LANL LA-UR-26-28806.
We gratefully acknowledge the support of the U.S. Department of Energy through
the LANL Laboratory Directed Research Development Program under project number
20250145ER and LANL's ASC Beyond Moore’s Law project.

\paragraph{AI Acknowledgement}

Research detailed in this manuscript was conducted in conjunction with AI assistants. The proof techniques generated in back and forth discussions between authors and between authors and AI. All steps have been verified by humans. The initial manuscript was prepared with the help of AI assistants, which was subsequently edited in detail by the authors.

\begingroup
\small
\bibliographystyle{abbrv}
\bibliography{paper-refs}

@ARTICLE{Flu00,
  author = {Jan Flusser},
  title = {{On the independence of rotation moment invariants}},
  journal = {Pattern Recognition},
  year = {2000},
  volume = {33},
  pages = {1405-1410},
  number = {9},
  doi = {10.1016/S0031-3203(99)00127-2}
}

@ARTICLE{Hu62,
  author = {Ming-Kuei Hu},
  title = {{Visual pattern recognition by moment invariants}},
  journal = {IRE Transactions on Information Theory},
  year = {1962},
  volume = {8},
  pages = {179-187},
  number = {2},
  issn = {0096-1000},
  doi = {10.1109/TIT.1962.1057692}
}

@ARTICLE{LD89,
  author = {C. H. Lo and H. S. Don},
  title = {{3-D Moment Forms: Their Construction and Application to Object Identification
	and Positioning}},
  journal = {IEEE Trans. Pattern Anal. Mach. Intell.},
  year = {1989},
  volume = {11},
  pages = {1053-1064},
  number = {10},
  address = {Los Alamitos, CA, USA},

  issn = {0162-8828},
  publisher = {IEEE Computer Society},
  doi = {10.1109/34.42836}
}

@INCOLLECTION{Suk2011tensor,
  author = {Suk, Tom{\'a}{\v{s}} and Flusser, Jan},
  title = {{Tensor Method for Constructing 3D Moment Invariants}},
  booktitle = {Computer Analysis of Images and Patterns},
  publisher = {Springer Berlin, Heidelberg},
  year = {2011},
  volume = {6855},
  series = {Lecture Notes in Computer Science},
  pages = {212-219},
  doi = {10.1007/978-3-642-23678-5_24}
}

@incollection{bujack2017tensor,
author="Bujack, Roxana
and Hagen, Hans",
editor="Schultz, Thomas
and {\"O}zarslan, Evren
and Hotz, Ingrid",
title="Moment Invariants for Multi-Dimensional Data",
booktitle="Modeling, Analysis, and Visualization of Anisotropy",
year="2017",
publisher="Springer International Publishing",
address="Cham",
pages="43--64",
isbn="978-3-319-61358-1",
  doi = {10.1007/978-3-319-61358-1_3}
}

@article{bujack2022systematic,
  title={Systematic generation of moment invariant bases for {2D} and {3D} tensor fields},
  author={Bujack, Roxana and Zhang, Xinhua and Suk, Tom{\'a}{\v{s}} and Rogers, David},
  journal={Pattern Recognition},
  volume={123},
  pages={108313},
  year={2022},
  publisher={Elsevier},
  doi = {10.1016/j.patcog.2021.108313}
}

@book{goodman2009symmetry,
  author = {Roe Goodman and Nolan R. Wallach},
  title = {Symmetry, Representations, and Invariants},
  series = {Graduate Texts in Mathematics},
  volume = {255},
  publisher = {Springer},
  year = {2009},
  doi = {10.1007/978-0-387-79852-3}
}

@inproceedings{langbein2009generalization,
  title={A generalization of moment invariants on {2D} vector fields to tensor fields of arbitrary order and dimension},
  author={Langbein, Max and Hagen, Hans},
  booktitle={Advances in Visual Computing},
  series={Lecture Notes in Computer Science},
  volume={5876},
  pages={1151--1160},
  year={2009},
  publisher={Springer},
  doi = {10.1007/978-3-642-10520-3_110}
}

@article{wood1996invariant,
  author = {Jeffrey Wood},
  title = {Invariant pattern recognition: A review},
  journal = {Pattern Recognition},
  volume = {29},
  number = {1},
  pages = {1--17},
  year = {1996},
  doi = {10.1016/0031-3203(95)00069-0},
  url = {https://www.sciencedirect.com/science/article/pii/0031320395000690}
}

@article{bandeira2023estimation,
  author = {Afonso S. Bandeira and Ben Blum-Smith and Joe Kileel and
            Jonathan Niles-Weed and Amelia Perry and Alexander S. Wein},
  title = {Estimation under group actions: recovering orbits from invariants},
  journal = {Applied and Computational Harmonic Analysis},
  volume = {66},
  pages = {236--319},
  year = {2023},
  doi = {10.1016/j.acha.2023.06.001},
  url = {https://arxiv.org/abs/1712.10163v4}
}

@article{bujack2025flexible,
  author = {Roxana Bujack and Emily Shinkle and Alice Allen and
            Tom{\'a}{\v{s}} Suk and Nicholas Lubbers},
  title = {Flexible Moment-Invariant Bases from Irreducible Tensors},
  journal = {arXiv preprint arXiv:2503.21939v2},
  year = {2025},
  url = {https://arxiv.org/abs/2503.21939v2}
}

@article{kemper2009separating,
  author = {Gregor Kemper},
  title = {Separating invariants},
  journal = {Journal of Symbolic Computation},
  volume = {44},
  number = {9},
  pages = {1212--1222},
  year = {2009},
  doi = {10.1016/j.jsc.2008.02.012}
}

@incollection{suk2026framework,
  author = {Tom{\'a}{\v{s}} Suk and Roxana Bujack},
  title = {Framework for Generation of Moment Invariants by Tensor Method},
  booktitle = {Computer Analysis of Images and Patterns},
  series = {Lecture Notes in Computer Science},
  volume = {15621},
  pages = {319--329},
  publisher = {Springer},
  year = {2026},
  doi = {10.1007/978-3-032-04968-1_27},
  note = {Proceedings of CAIP 2025}
}

@article{allen2026optimal,
  author = {Alice E. A. Allen and Emily Shinkle and Roxana Bujack and Nicholas Lubbers},
  title = {Optimal invariant sets for atomistic machine learning},
  journal = {npj Computational Materials},
  volume = {12},
  pages = {75},
  year = {2026},
  doi = {10.1038/s41524-025-01948-0}
}

@book{miller2005combinatorial,
  author    = {Ezra Miller and Bernd Sturmfels},
  title     = {Combinatorial Commutative Algebra},
  series    = {Graduate Texts in Mathematics},
  volume    = {227},
  publisher = {Springer},
  year      = {2005},
  doi       = {10.1007/b138602}
}
\endgroup
\end{document}